\documentclass[12pt]{article}
\usepackage{latexsym,amsfonts,amsmath,amsthm}
\usepackage{amssymb}
\usepackage[hidelinks]{hyperref}

\newtheorem{theorem}{Theorem}
\newtheorem{lemma}[theorem]{Lemma}
\newtheorem{coro}[theorem]{Corollary}
\newtheorem{defi}[theorem]{Definition}
\newtheorem{rem}[theorem]{Remark}
\newtheorem{pro}[theorem]{Proposition}

\newcommand{\NN}{{\mathbb N}}
\newcommand{\ZZ}{{\mathbb Z}}
\newcommand{\RR}{{\mathbb R}}
\newcommand{\FF}{{\mathbb F}}
\newcommand{\bsx}{\boldsymbol{x}}
\newcommand{\bsy}{\boldsymbol{y}}

\newcommand{\bsh}{\boldsymbol{h}}
\newcommand{\bsk}{\boldsymbol{k}}
\newcommand{\bsalpha}{\boldsymbol{\alpha}}
\newcommand{\bsbeta}{\boldsymbol{\beta}}
\newcommand{\bsgamma}{\boldsymbol{\gamma}}
\newcommand{\bszero}{\boldsymbol{0}}
\newcommand{\cP}{\mathcal{P}}
\newcommand{\cQ}{\mathcal{Q}}
\newcommand{\cR}{\mathcal{R}}
\newcommand{\uu}{\mathfrak{u}}
\newcommand{\vv}{\mathfrak{v}}
\newcommand{\icomp}{\mathtt{i}}
\newcommand{\npoint}{\bsx_0,\ldots,\bsx_{N-1}}
\newcommand{\disc}{D_N^{\ast}}
\newcommand{\rd}{\,{\rm d}}

\begin{document}
\title{The inverse of the star discrepancy\\ of Korobov's $p$-sets depends quasi-polynomially\\ on the dimension and the error}
\author{Josef Dick\ \ and Friedrich Pillichshammer}

\date{}
\maketitle

\begin{abstract}
The star discrepancy of a finite point set in the unit cube is the largest absolute difference, over all axis-parallel boxes anchored at the origin, between the proportion of points in the box and its volume. For a prime $p$ and a dimension $s$ consider Korobov's $p$-sets $\cP_{p,s}=\{(\{n/p\},\{n^2/p\},\ldots,\{n^s/p\}) : 0\le n<p\}$, $\cQ_{p^2,s}=\{(\{n/p^2\},\{n^2/p^2\},\ldots,\{n^s/p^2\}) : 0\le n<p^2\}$ and $\cR_{p^2,s}=\{(\{k/p\},\{ak/p\},\ldots,\{a^{s-1}k/p\}) : 0\le a,k<p\}$, where $\{x\}$ denotes the fractional part of $x$. We show that these point sets give explicit constructions for which the (unweighted) star discrepancy is quasi-polynomially tractable: for every $s$ and every $\varepsilon\in(0,1)$, each of them has star discrepancy at most $\varepsilon$ as soon as its number of points $N$ ($N=p$ for $\cP_{p,s}$ and $N=p^2$ for the other two) satisfies $N\ge\mathrm{e}^{x}$, where $x=50\,(1+\log s)(1+\log\varepsilon^{-1})$, and suitable primes exist with $N\le16\,\mathrm{e}^{x}$. The proof combines bounds on the discrepancy of low-dimensional projections, which follow from the Weil bound, with a truncated inclusion-exclusion argument. We also derive a dimension-independent bound for the weighted star discrepancy under polynomially decaying product weights.
\end{abstract}

\centerline{\begin{minipage}[c]{130mm}{
{\em Keywords:} Star discrepancy, curse of dimensionality, tractability, numerical integration, quasi-Monte Carlo\\
{\em MSC 2020:} 11K38, 65C05, 65Y20}
\end{minipage}}

\section{Introduction}

Quasi-Monte Carlo (QMC) rules approximate the integral of a function $f$ over the $s$-dimensional unit cube by the equal-weight average over a deterministic point set $\cP=\{\npoint\}\subseteq[0,1)^s$:
\[\int_{[0,1)^s}f(\bsx)\rd\bsx\approx\frac1N\sum_{n=0}^{N-1}f(\bsx_n).\]
The quality of $\cP$ is commonly measured by its star discrepancy
\[\disc(\cP):=\sup_{\bsalpha\in[0,1]^s}\left|\frac{\#\{n\in\{0,\ldots,N-1\} : \bsx_n\in[\bszero,\bsalpha)\}}{N}-\alpha_1\cdots\alpha_s\right|,\]
where $\bsalpha=(\alpha_1,\ldots,\alpha_s)$ and $[\bszero,\bsalpha)=\prod_{j=1}^s[0,\alpha_j)$. In words, $\disc(\cP)$ is the largest deviation between the empirical distribution of $\cP$ and the uniform distribution, measured over all boxes anchored at the origin. The importance of this quantity comes from the Koksma--Hlawka inequality
\[\left|\int_{[0,1)^s}f(\bsx)\rd\bsx-\frac1N\sum_{n=0}^{N-1}f(\bsx_n)\right|\le\disc(\cP)\,V_{\mathrm{HK}}(f),\]
where $V_{\mathrm{HK}}(f)$ denotes the variation of $f$ in the sense of Hardy and Krause. The inequality separates the integration error into a factor that depends only on the integrand and a factor that depends only on the point set, so point sets with small star discrepancy give small worst-case errors for integrands of bounded variation. Moreover, the star discrepancy is itself the worst-case error of the QMC rule for a suitable unit ball of functions. See, for example, \cite{DP10,dt,kuinie,niesiam} for background.

A natural question is how many points are needed to make the star discrepancy small, and how this number grows with the dimension. This is measured by the {\it inverse of the star discrepancy}: for $\varepsilon\in(0,1)$ and $s\in\NN$ let
\[N_{\min}(\varepsilon,s):=\min\{N\in\NN : \mbox{some $N$-element (multi-)set $\cP$ in $[0,1)^s$ has $\disc(\cP)\le\varepsilon$}\},\]
the smallest number of points for which there is a point set in $[0,1)^s$ with star discrepancy at most $\varepsilon$. This quantity is also known as the information complexity of the star discrepancy.

To describe how many points a particular construction needs, we consider a sequence of point sets. Let $\mathcal{N}\subseteq\NN$ be an infinite set of admissible numbers of points and, for every $s\in\NN$ and $N\in\mathcal{N}$, let $\cP_{N,s}$ be an $N$-element (multi-)set in $[0,1)^s$. Analogously, the inverse of the star discrepancy of the sequence $\mathcal{S}=(\cP_{N,s})_{N\in\mathcal{N},\,s\in\NN}$ is
\[N_{\mathcal{S}}(\varepsilon,s):=\min\{N\in\mathcal{N} : \disc(\cP_{N,s})\le\varepsilon\},\]
with $\min\emptyset:=\infty$. For instance, for infinite sequences $(\bsx_n^{(s)})_{n\ge0}$ in $[0,1)^s$, such as the Halton sequences, one takes $\mathcal{N}=\NN$ and $\cP_{N,s}=\{\bsx_0^{(s)},\ldots,\bsx_{N-1}^{(s)}\}$, while for the $p$-sets studied below $\mathcal{N}$ consists of the primes or of the squares of primes. Since $\disc(\cP_{N,s})$ need not be monotone in $N$, one may also require $\disc(\cP_{M,s})\le\varepsilon$ for all $M\in\mathcal{N}$ with $M\ge N$; our bounds hold in this stronger sense as well. Clearly $N_{\min}(\varepsilon,s)\le N_{\mathcal{S}}(\varepsilon,s)$ for every sequence $\mathcal{S}$, so a bound on $N_{\mathcal{S}}(\varepsilon,s)$ for an explicit sequence shows that the same bound on $N_{\min}(\varepsilon,s)$ is attained by explicit point sets.

{\it Classical bounds.} The best known explicit constructions, such as the Halton sequence, $(t,s)$-sequences and digital nets (Sobol', Faure, Niederreiter, Niederreiter--Xing) and good lattice rules, achieve for fixed dimension $s \in \NN$ 
\[\disc(\cP)\le C_s\,\frac{(\log N)^{s-1}}{N}\qquad\mbox{or}\qquad\disc(\cP)\le C_s\,\frac{(\log N)^{s}}{N},\]
where the constant $C_s>0$ depends on $s$ but is otherwise independent of $N$. This is optimal in $N$ up to the power of the logarithm \cite{DP10,kuinie,niesiam}. For fixed $s$ this is a very good rate. As a function of the dimension, however, these bounds are poor. The function $N\mapsto(\log N)^s/N$ increases for $N\le\mathrm{e}^s$, and it falls below a fixed $\varepsilon$ only once $N$ is exponentially large in $s$. So the bounds say nothing for practically relevant sample sizes in high dimensions, even when the constants $C_s$ are small.

{\it Polynomial tractability.} Heinrich, Novak, Wasilkowski and Wo\'zniakowski~\cite{hnww} showed that the situation is much better than the classical bounds suggest. For all $N$ and $s$ there exists an $N$-point set $\cP_{N,s}\subseteq[0,1)^s$ with
\[\disc(\cP_{N,s})\le C\sqrt{\frac{s}{N}},\]
where $C>0$ is an absolute constant. Aistleitner~\cite{Aist11} showed that one can take $C=10$, and this was further improved in several papers. The best known value is $C=2.3463$, due to Suzuki~\cite{Su26}. Consequently, $N_{\min}(\varepsilon,s)\le \lceil C^2 s\varepsilon^{-2}\rceil$. In the language of information-based complexity, the star discrepancy is {\it polynomially tractable}. Conversely, Hinrichs \cite{hin} proved $N_{\min}(\varepsilon,s)\ge c\,s\,\varepsilon^{-1}$ for $\varepsilon\le\varepsilon_0$, so the linear dependence on $s$ cannot be improved, and the star discrepancy is not strongly polynomially tractable. An elementary argument for this linear barrier was given by Steinerberger \cite{Steinerberger23}. See \cite{NW08,NW10,novwoz} for a comprehensive treatment of tractability.

The bound of \cite{hnww} is proved by a probabilistic argument (random points combined with large deviation inequalities and covering numbers), and it is not known how to construct such point sets explicitly. The derandomization of Doerr, Gnewuch and Srivastav \cite{dgs} gives a deterministic algorithm, but its running time grows like $C^s s^s(\log s)^s\varepsilon^{-2(s+2)}$, which is prohibitive; for further derandomized constructions see \cite{DGW10}. Finding explicit sequences of point sets for which the inverse of the star discrepancy depends only polynomially on $s$ is a well-known open problem in tractability theory \cite{NW10}. For the weighted star discrepancy, where the influence of the coordinates decays according to weights $\gamma_j$, explicit constructions with dimension-independent bounds are known under suitable conditions on the weights. Examples are the Niederreiter, Sobol' and Halton sequences, and Korobov's $p$-sets, whose weighted star discrepancy was analyzed in \cite{DP}. For the unweighted star discrepancy, however, all known explicit constructions require a number of points that grows exponentially, or faster, in $s$.

Two recent lines of work come closer to this goal. First, explicit constructions, among them Korobov's $p$-sets, achieve polynomial tractability for numerical integration in subspaces of the Wiener algebra, i.e., for functions with absolutely convergent Fourier series \cite{D14,DGS25,G23}. This problem is related to the star discrepancy problem, but the results do not transfer directly, since indicator functions of boxes do not have absolutely convergent Fourier series. Second, Dick and Pillichshammer \cite{DP26} reduced the randomness needed in the probabilistic approach to a finite, structured family of candidates. They consider multiset unions of $2^m$ Korobov polynomial lattice point sets over $\FF_2$ with $2^m$ points each, where every lattice point set is shifted by an independent random digital shift of depth $m$. They show that for every $\delta\in(0,1)$, with probability at least $\delta$, the resulting multiset $\cP$ of $N=2^{2m}$ points satisfies
\[\disc(\cP)\le (1.723\ldots)\times\frac{s(\log(2N)+1)+\log2-\log(1-\delta)}{\sqrt N}.\]
This holds both when the generating polynomials are chosen at random and when the union runs over {\it all} Korobov polynomial lattice point sets. The latter is a polynomial analogue of the $p$-set $\cR_{p^2,s}$ (see Section~\ref{sec_setting}), with each component randomly shifted. Consequently, with probability at least $\delta$, the inverse of the star discrepancy of the resulting sequence of point sets depends only polynomially on $s$. The proof is based on Bernstein's inequality and is still non-constructive, but it reduces the search space from a continuum to a finite, explicitly parametrized set of candidates, namely the digital shifts. As a follow-up, the same approach is developed in \cite{DD26} for usual (non-polynomial) lattice point sets.

In the present paper, we show that Korobov's $p$-sets give an explicit solution to a slightly weaker problem. Consider the sequence of the $p$-sets
\[\cP_{p,s}=\{(\{n/p\},\{n^2/p\},\ldots,\{n^s/p\}) : 0\le n<p\},\qquad p\mbox{ prime}.\]
For every $s$ and $\varepsilon$, each $\cP_{p,s}$ with $p\ge\exp\big(50\,(1+\log s)(1+\log\varepsilon^{-1})\big)$ satisfies $D_p^\ast(\cP_{p,s})\le\varepsilon$, so the inverse of the star discrepancy of this sequence is at most $4\exp\big(50\,(1+\log s)(1+\log\varepsilon^{-1})\big)$. Analogous statements hold for the related $p$-sets $\cQ_{p^2,s}$ and $\cR_{p^2,s}$ with $p^2$ points, defined in Section~\ref{sec_setting}.
In particular, the star discrepancy is {\it quasi-polynomially tractable} in the sense of Gnewuch and Wo\'zniakowski~\cite{GW}, with explicit point sets. The required number of points is $N=(\mathrm{e}s)^{O(1+\log\varepsilon^{-1})}$, which for fixed $\varepsilon$ is polynomial in $s$, in contrast to the exponential growth of the classical bounds. The proof transfers bounds on the low-dimensional projections, which follow from the Weil bound for exponential sums, to the full star discrepancy by a truncated inclusion-exclusion argument. Compared with \cite{DP26}, our point sets are completely deterministic, with no random shifts or random choices of any kind. In exchange we obtain quasi-polynomial rather than polynomial dependence on $s$. The arithmetic input is closely related: the bound on the number of zeros of $h_1+h_2a+\cdots+h_sa^{s-1}$ in Item~3 of Lemma~\ref{le_expsums}, which is behind our bound for $\cR_{p^2,s}$, is also the key ingredient of the variance estimate in \cite{DP26}. As a by-product, we obtain dimension-independent bounds for the weighted star discrepancy under polynomially decaying product weights.

In Section~\ref{sec_setting} we introduce further notation, define the $p$-sets and quasi-polynomial tractability, and present the main results for the unweighted star discrepancy. In Section~\ref{sec:wdisc} we briefly discuss a consequence for the weighted star discrepancy. The proofs will be given in Section~\ref{sec:proofs}.

\section{Setting and main results}\label{sec_setting}

\paragraph{Discrepancy.} For an $N$-element (multi-)set $\cP=\{\npoint\}$ in $[0,1)^s$ and a Lebesgue integrable function $f:[0,1)^s\to\RR$ we write
\[\Delta_{\cP}(f):=\frac{1}{N}\sum_{n=0}^{N-1} f(\bsx_n)-\int_{[0,1)^s} f(\bsx)\rd\bsx ,\]
and for a measurable set $E\subseteq[0,1)^s$ we put $\Delta_{\cP}(E):=\Delta_{\cP}(\mathbf{1}_E)=\#\{n:\bsx_n\in E\}/N-\lambda(E)$, where $\lambda$ denotes the Lebesgue measure. Clearly $\Delta_{\cP}$ is linear in $f$. Obviously, $\disc(\cP)=\sup_{\bsalpha\in[0,1]^s}|\Delta_{\cP}([\bszero,\bsalpha))|$, where $\bsalpha=(\alpha_1,\ldots,\alpha_s)$ and $[\bszero,\bsalpha)=\prod_{j=1}^s[0,\alpha_j)$. Besides the star discrepancy we need also the extreme discrepancy
\[D_N(\cP):=\sup_{J}\left|\Delta_{\cP}(J)\right|,\]
where the supremum is over all boxes $J=\prod_{j=1}^s[a_j,b_j)\subseteq[0,1)^s$. Since the anchored boxes $[\bszero,\bsalpha)$ in the definition of the star discrepancy are among these boxes, $\disc(\cP)\le D_N(\cP)$.

For $\emptyset\ne\vv\subseteq[s]:=\{1,\ldots,s\}$ let $\cP_\vv$ denote the projection of $\cP$ onto the coordinates in $\vv$. This is a multiset of $N$ points in $[0,1)^{|\vv|}$. If $J=\prod_{j=1}^s[a_j,b_j)$ with $[a_j,b_j)=[0,1)$ for all $j\notin\vv$, then $\Delta_{\cP}(J)=\Delta_{\cP_\vv}(\prod_{j\in\vv}[a_j,b_j))$, and hence $|\Delta_{\cP}(J)|\le D_N(\cP_\vv)$.

\paragraph{Quasi-polynomial tractability.} We use the following notion of tractability for the inverse of the star discrepancy $N_{\min}(\varepsilon,s)$ defined in the introduction.

\begin{defi}[Gnewuch and Wo\'zniakowski \cite{GW}]\rm
The star discrepancy is {\it quasi-polynomially tractable} if there are $C,t>0$ such that
\[N_{\min}(\varepsilon,s)\le C\exp\big(t(1+\log s)(1+\log\varepsilon^{-1})\big)\quad\mbox{for all } s\in\NN,\ \varepsilon\in(0,1).\]
\end{defi}

Since the star discrepancy is polynomially tractable \cite{hnww}, it is also quasi-polynomially tractable, but only through an existence argument. The point of the following results is that the point sets are completely explicit.

\paragraph{Korobov's $p$-sets.} For a prime $p$ we consider the $p$-sets of Korobov~\cite{kor} and of Hua and Wang~\cite{huawang}:
\begin{align*}
\cP_{p,s}&:=\left\{\left(\left\{\frac{n}{p}\right\},\left\{\frac{n^2}{p}\right\},\ldots,\left\{\frac{n^s}{p}\right\}\right) : n=0,1,\ldots,p-1\right\},\\
\cQ_{p^2,s}&:=\left\{\left(\left\{\frac{n}{p^2}\right\},\left\{\frac{n^2}{p^2}\right\},\ldots,\left\{\frac{n^s}{p^2}\right\}\right) : n=0,1,\ldots,p^2-1\right\},\\
\cR_{p^2,s}&:=\left\{\left(\left\{\frac{k}{p}\right\},\left\{\frac{ak}{p}\right\},\ldots,\left\{\frac{a^{s-1}k}{p}\right\}\right) : a,k=0,1,\ldots,p-1\right\},
\end{align*}
where $\{x\}$ denotes the fractional part of a real $x$. Obviously, $\# \cP_{p,s}=p$ and $\# \cQ_{p^2,s} = \# \cR_{p^2,s} =p^2$ (we consider $\cR_{p^2,s}$ as a multiset, i.e., a set in which the multiplicity of elements matters) and each of the three point sets is contained in $[0,1)^s$.

\paragraph{Main results.} Throughout, $\log$ denotes the natural logarithm. For $M\ge2$ we put
\[L_M:=\frac{2}{\pi}\log M+\frac{7}{5},\]
and we denote by $c_0=3.5911\ldots$ the unique solution $c>\mathrm{e}$ of the equation $c\,(\log c-1)=1$.

\begin{theorem}\label{thm_main}
Let $p\ge 3$ be a prime and let $s\in\NN$.
\begin{enumerate}
\item We have
\[D_p^\ast(\cP_{p,s})\le\frac{s}{\sqrt p}\,L_p^s,\qquad D_{p^2}^\ast(\cQ_{p^2,s})\le\frac{2s}{p}\,L_{p^2}^s,\qquad D_{p^2}^\ast(\cR_{p^2,s})\le\frac{s}{p}\,L_p^s.\]
\item For every $k\in\NN$ with $k<s$ we have
\begin{align*}
D_p^\ast(\cP_{p,s}) &\le (\mathrm{e}+1)\,\mathrm{e}^{-k/c_0}+\frac{s}{\sqrt{p}}\left(\frac{\mathrm{e}\,s\,L_p}{k}\right)^{k},\\
D_{p^2}^\ast(\cQ_{p^2,s}) &\le (\mathrm{e}+1)\,\mathrm{e}^{-k/c_0}+\frac{2s}{p}\left(\frac{\mathrm{e}\,s\,L_{p^2}}{k}\right)^{k},\\
D_{p^2}^\ast(\cR_{p^2,s}) &\le (\mathrm{e}+1)\,\mathrm{e}^{-k/c_0}+\frac{s}{p}\left(\frac{\mathrm{e}\,s\,L_p}{k}\right)^{k}.
\end{align*}
\end{enumerate}
\end{theorem}

Part~1 is the classical type of bound, with dimension-dependence $L_p^s\approx(\frac{2}{\pi}\log p)^s$. In Part~2 the exponent $s$ is replaced by a free parameter $k$, at the price of an additive error $(\mathrm{e}+1)\mathrm{e}^{-k/c_0}$ that depends neither on $p$ nor on $s$. Since $k\approx c_0\log \varepsilon^{-1}$ suffices for accuracy $\varepsilon$, this gives quasi-polynomial tractability.

\begin{coro}\label{cor_qpt}
Let $s\in\NN$ and $\varepsilon\in(0,1)$, and put $x_0:=50\,(1+\log s)(1+\log\varepsilon^{-1})$.
\begin{enumerate}
\item Every prime $p$ with $\log p\ge x_0$ satisfies $D_p^\ast(\cP_{p,s})\le\varepsilon$. In particular, there exists such a prime with $p\le 4\mathrm{e}^{x_0}$.
\item Every prime $p$ with $\log(p^2)\ge x_0$ satisfies $D_{p^2}^\ast(\cQ_{p^2,s})\le\varepsilon$ and $D_{p^2}^\ast(\cR_{p^2,s})\le\varepsilon$. In particular, there exists such a prime with $N=p^2\le 16\mathrm{e}^{x_0}$.
\end{enumerate}
Hence $N_{\min}(\varepsilon,s)\le4\mathrm{e}^{x_0}$, i.e., the star discrepancy is quasi-polynomially tractable with $C=4$ and $t=50$.
\end{coro}

In the notation of the introduction, consider the sequences $(\cP_{p,s})$, $(\cQ_{p^2,s})$ and $(\cR_{p^2,s})$, where $p$ runs through the primes and $s\in\NN$; thus $\mathcal{N}$ is the set of primes for the first sequence and the set of squares of primes for the other two. Write $N_{\cP}(\varepsilon,s)$, $N_{\cQ}(\varepsilon,s)$ and $N_{\cR}(\varepsilon,s)$ for their inverses of the star discrepancy. Corollary~\ref{cor_qpt} shows that $N_{\cP}(\varepsilon,s)\le4\mathrm{e}^{x_0}$ and $N_{\cQ}(\varepsilon,s),N_{\cR}(\varepsilon,s)\le16\mathrm{e}^{x_0}$; in fact, every member of these sequences with at least $\mathrm{e}^{x_0}$ points has star discrepancy at most $\varepsilon$. Thus the inverse of the star discrepancy of each of these explicit sequences depends only quasi-polynomially on the dimension $s$ and the error $\varepsilon$, and the bound on $N_{\min}(\varepsilon,s)$ in Corollary~\ref{cor_qpt} is attained by explicit point sets.

Choosing $k$ in dependence on $p$ and $s$ gives the following convergence rate.

\begin{coro}\label{cor_rate}
For every prime $p\ge3$ and every $s\in\NN$ we have, with $N:=p^2$,
\begin{align*}
D_p^\ast(\cP_{p,s})&\le 5\exp\left(-\frac{\log p}{4c_0\log(\mathrm{e}\,s\,L_p)}\right)+\frac{s}{p^{1/4}},\\
D_{N}^\ast(\cQ_{N,s})&\le 5\exp\left(-\frac{\log N}{4c_0\log(\mathrm{e}\,s\,L_N)}\right)+\frac{2s}{N^{1/4}},\\
D_{N}^\ast(\cR_{N,s})&\le 5\exp\left(-\frac{\log N}{4c_0\log(\mathrm{e}\,s\,L_N)}\right)+\frac{s}{N^{1/4}}.
\end{align*}
\end{coro}

In terms of the number of points, all three $p$-sets satisfy essentially the same bound. In each of them the dimension enters the exponent of $p$ only through $\log s$; for instance, $D_p^\ast(\cP_{p,s})\le\varepsilon$ as soon as $\log p\gtrsim \log(\varepsilon^{-1})\,\log(s\log p)+\log(s/\varepsilon)$.

\section{A consequence for the weighted star discrepancy}\label{sec:wdisc}

Let $(\gamma_j)_{j \ge 1}$ be a sequence of positive real numbers and define for $\emptyset \neq \mathfrak{u} \subseteq [s]$ the quantities $\gamma_{\mathfrak{u}} := \prod_{j \in \mathfrak{u}} \gamma_j$, which are to be viewed as so-called product weights corresponding to the projection defined by $\mathfrak{u}$. Then, for a point set $\cP$ in $[0,1)^s$ the weighted star discrepancy is defined as 
\[D_{N,{\bsgamma}}^*(\cP):=\sup_{\bsalpha \in [0,1]^s} \max_{\emptyset \ne \uu \subseteq [s]}
\gamma_{\uu} \left|\Delta_{\cP_\uu}\left(\prod_{j \in \uu}[0,\alpha_j)\right)\right| = \max_{\emptyset\ne \uu\subseteq [s]} \gamma_{\uu} D_N^{\ast}(\cP_\uu).\]
Detailed information, as well as a thematic contextualization and the motivation behind the term, can be found in \cite{DP10,NW10,P18,SW98}.

As in \cite{DP}, we are interested in the weighted star discrepancy of $p$-sets. Every initial-segment projection of a $p$-set is again a $p$-set: $(\cP_{p,s})_{[d]}=\cP_{p,d}$ for $d\le s$. Combined with the unweighted result, this gives a dimension-independent bound for weighted star discrepancy, under conditions on the weights that the Fourier approach of \cite{DP} cannot handle.

\begin{coro}\label{cor_weighted}
Let the product weights satisfy $1\ge\gamma_1\ge\gamma_2\ge\cdots>0$. For $\varepsilon\in(0,1)$ let $s_\varepsilon:=\#\{j\in\NN:\gamma_j>\varepsilon\}$, which we assume to be finite. Then for every $s\in\NN$ and every prime $p$,
\[D_{p,\bsgamma}^\ast(\cP_{p,s})\le\max\big(\varepsilon,\,D_p^\ast(\cP_{p,\min(s,s_\varepsilon)})\big),\]
where the second term is omitted if $s_\varepsilon=0$. Consequently there exists a prime
\[p\le4\exp\big(50\,(1+\log \max(1,s_\varepsilon))(1+\log\varepsilon^{-1})\big)\]
with $D_{p,\bsgamma}^\ast(\cP_{p,s})\le\varepsilon$ for all $s\in\NN$ simultaneously. For example, if $\gamma_j\le Cj^{-\alpha}$ for some $C\ge1$ and $\alpha>0$ (replacing $C$ by $\max(C,1)$, we may assume $C\ge1$), then $\log \max(1,s_\varepsilon)\le\alpha^{-1}\log(C/\varepsilon)$. In that case the inverse of the weighted star discrepancy of the sequence $(\cP_{p,s})$, defined as in the introduction with $D_{p,\bsgamma}^\ast$ in place of $D_p^\ast$, is bounded by $\exp(\kappa(C,\alpha)(1+\log\varepsilon^{-1})^2)$, independently of the dimension, where the quantity $\kappa(C,\alpha)>0$ depends only on $C$ and $\alpha$.
\end{coro}

\section{The proofs}\label{sec:proofs}

We start with some auxiliary results in Sections~\ref{sub1} and \ref{sub2}. The proof of the main results will be given in Section~\ref{sub3} and of the result for weighted star discrepancy in Section~\ref{sub4}.

\subsection{Projection bounds}\label{sub1}

We use the following results. For an integer $M\ge2$ let $C(M):=(-M/2,M/2]\cap\ZZ$, $C_d(M):=C(M)^d$ and $C_d^\ast(M):=C_d(M)\setminus\{\bszero\}$. For $h\in C(M)$ put $r(h,M):=1$ if $h=0$ and $r(h,M):=M\sin(\pi|h|/M)$ if $h\ne0$. For $\bsh=(h_1,\ldots,h_d)\in C_d(M)$ put $r(\bsh,M):=\prod_{j=1}^d r(h_j,M)$.

\begin{lemma}[Niederreiter {\cite[Theorem~3.10 and Lemma~3.13]{niesiam}}]\label{le_nied}
Let $M\ge2$ and $N\ge1$ be integers, let $\bsy_0,\ldots,\bsy_{N-1}\in\ZZ^d$, and let $\cP$ consist of the points $\bsx_n=\{\bsy_n/M\}$, $n=0,\ldots,N-1$. Then
\[D_N(\cP)\le\frac{d}{M}+\sum_{\bsh\in C_d^\ast(M)}\frac{1}{r(\bsh,M)}\left|\frac1N\sum_{n=0}^{N-1}\exp(2\pi\icomp\,\bsh\cdot\bsy_n/M)\right|.\]
Moreover, $\sum_{\bsh\in C_d(M)}r(\bsh,M)^{-1}<L_M^{\,d}$, and hence $\sum_{\bsh\in C_d^\ast(M)}r(\bsh,M)^{-1}<L_M^{\,d}-1$.
\end{lemma}

\begin{lemma}\label{le_expsums}
Let $p\ge3$ be a prime, let $d\in\NN$, and let $h_1,\ldots,h_d\in\ZZ$ be such that $p\nmid h_j$ for at least one $j\in[d]$. Put $f(x)=h_1x+h_2x^2+\cdots+h_dx^d$ and $g(x)=h_1+h_2x+\cdots+h_dx^{d-1}$. Then:
\begin{enumerate}
\item $\left|\sum_{n=0}^{p-1}\exp(2\pi\icomp f(n)/p)\right|\le(d-1)\sqrt p$;
\item if $d<p$, then $|\sum_{n=0}^{p^2-1}\exp(2\pi\icomp f(n)/p^2)|\le(d-1)p$;
\item $\#\{a\in\{0,\ldots,p-1\} : g(a)\equiv0\pmod p\}\le d-1$.
\end{enumerate}
\end{lemma}

\begin{proof}
1.~For $d<p$ the polynomial $f$ is nonconstant over $\FF_p$ of degree at most $d$, and the claim is the Weil bound \cite{weil}; see also \cite[Lemma~3]{DP}. For $d\ge p$ the claim is trivial, since then $(d-1)\sqrt p\ge(p-1)\sqrt p\ge p$ for $p\ge3$.

2.~Let $d<p$. Write $n=n_0+pn_1$ with $n_0,n_1\in\{0,\ldots,p-1\}$. We have $f(n_0+pn_1) \equiv f(n_0)+p n_1 f'(n_0) \pmod{p^2}$, because
\begin{align*}
f(n_0+pn_1) = & \sum_{i=1}^d h_i \sum_{j=0}^i \binom{i}{j} n_0^{i-j} (p n_1)^j =\sum_{j=0}^d (p n_1)^j \sum_{i=\max(j,1)}^d \binom{i}{j} n_0^{i-j} h_i \\
\equiv & \sum_{i=1}^d h_i n_0^i + p n_1 \sum_{i=1}^d i h_i n_0^{i-1} \pmod{p^2} \equiv f(n_0)+ p n_1 f'(n_0) \pmod{p^2}.
\end{align*}
Hence
\begin{align*}
\sum_{n=0}^{p^2-1}\exp(2\pi\icomp f(n)/p^2)= & \sum_{n_0=0}^{p-1}\exp(2\pi\icomp f(n_0)/p^2)\sum_{n_1=0}^{p-1}\exp(2\pi\icomp\, n_1 f'(n_0)/p)\\
= & p\sum_{\substack{n_0=0\\ f'(n_0)\equiv0\ (\mathrm{mod}\ p)}}^{p-1}\exp(2\pi\icomp f(n_0)/p^2).
\end{align*}
The derivative $f'(x)=\sum_{j=1}^d jh_jx^{j-1}$ has degree at most $d-1$. It is nonzero over $\FF_p$, because $p\nmid j$ for $j\le d<p$ and $p\nmid h_j$ for some $j$. So it has at most $d-1$ zeros in $\FF_p$, and the claim follows.

3.~If $d-1\ge p$, the claim is trivial. Otherwise $g$ is a nonzero polynomial over $\FF_p$ of degree at most $d-1$, so it has at most $d-1$ zeros in $\FF_p$.
\end{proof}

\begin{pro}\label{pro_proj}
Let $p\ge3$ be a prime, let $\emptyset\ne\vv\subseteq[s]$ and $d:=\max\vv$. Then
\begin{align*}
D_p((\cP_{p,s})_\vv)&\le\frac{|\vv|}{p}+\frac{d-1}{\sqrt p}\left(L_p^{|\vv|}-1\right)\le\frac{s}{\sqrt p}\,L_p^{|\vv|},\\
D_{p^2}((\cQ_{p^2,s})_\vv)&\le\frac{|\vv|}{p^2}+\frac{d-1}{p}\left(L_{p^2}^{|\vv|}-1\right)+\frac{d-1}{p^{3/2}}\left(L_p^{|\vv|}-1\right)\le\frac{2s}{p}\,L_{p^2}^{|\vv|},\\
D_{p^2}((\cR_{p^2,s})_\vv)&\le\frac{|\vv|}{p}+\frac{d-1}{p}\left(L_p^{|\vv|}-1\right)\le\frac{s}{p}\,L_p^{|\vv|}.
\end{align*}
\end{pro}

\begin{proof}
Note that $L_p\ge L_3>2$. Hence $L_p^{m}\ge1+m(L_p-1)\ge m$ for all $m\in\NN$, and the same holds for $L_{p^2}\ge L_p$. We use this repeatedly in the form $|\vv|\le L^{|\vv|}$.

{\it The set $\cP_{p,s}$.} Here $(\cP_{p,s})_\vv$ consists of the points $\{\bsy_n/p\}$ with $\bsy_n=(n^j)_{j\in\vv}$, $n=0,\ldots,p-1$. Let $\bsh=(h_j)_{j\in\vv}\in C_{|\vv|}^\ast(p)$, and put $h_j=0$ for $j\in[d]\setminus\vv$. Since $0<\max_j|h_j|\le p/2$, some $h_j$ is not divisible by $p$. Item~1 of Lemma~\ref{le_expsums} then gives $|\frac1p\sum_{n=0}^{p-1}\exp(2\pi\icomp\,\bsh\cdot\bsy_n/p)|\le(d-1)/\sqrt p$. Now Lemma~\ref{le_nied} with $M=N=p$ gives the first inequality. The second follows from $|\vv|/p\le L_p^{|\vv|}/\sqrt p$ and $d-1\le s-1$.

{\it The set $\cQ_{p^2,s}$.} If $d\ge p$, both claimed bounds are trivial. Indeed, $L_{p^2}\ge\frac4\pi\log3+\frac75>2.79$, so the middle term alone is at least $\frac{p-1}{p}(L_{p^2}-1)\ge\frac23\cdot1.79>1$. Moreover $\frac{2s}{p}L_{p^2}^{|\vv|}\ge2$, since $s\ge d\ge p$. Both bounds therefore exceed $1\ge D_{p^2}((\cQ_{p^2,s})_\vv)$. So let $d<p$. Here $M=N=p^2$ and $\bsy_n=(n^j)_{j\in\vv}$. We split the sum in Lemma~\ref{le_nied} into two parts.

First, let $\bsh\in C_{|\vv|}^\ast(p^2)$ with $p\nmid h_j$ for some $j$. By Item~2 of Lemma~\ref{le_expsums} (recall $d<p$) the normalized exponential sum is at most $(d-1)p/p^2=(d-1)/p$. The sum of $1/r(\bsh,p^2)$ over these $\bsh$ is less than $L_{p^2}^{|\vv|}-1$.

Second, let $\bsh\in C_{|\vv|}^\ast(p^2)$ with $p\mid h_j$ for all $j$. Then $\bsh=p\bsk$ with $\bsk\in C_{|\vv|}^\ast(p)$, and
\[\frac1{p^2}\sum_{n=0}^{p^2-1}\exp(2\pi\icomp\,\bsk\cdot\bsy_n/p)=\frac1{p}\sum_{n=0}^{p-1}\exp(2\pi\icomp\,\bsk\cdot\bsy_n/p),\]
which by Item~1 of Lemma~\ref{le_expsums} has absolute value at most $(d-1)/\sqrt p$. Moreover, $r(pk,p^2)=p^2\sin(\pi|k|/p)=p\,r(k,p)$ for $k\ne0$. Since $\bsk\ne\bszero$, this gives $r(\bsh,p^2)\ge p\,r(\bsk,p)$. Hence these $\bsh$ contribute at most $\frac{d-1}{p^{3/2}}\sum_{\bsk\in C_{|\vv|}^\ast(p)}r(\bsk,p)^{-1}<\frac{d-1}{p^{3/2}}(L_p^{|\vv|}-1)$.

This proves the first inequality. For the second, use $L_p\le L_{p^2}$, $1+p^{-1/2}\le2$ and $|\vv|/p^2\le L_{p^2}^{|\vv|}/p$. This gives the bound $\frac1p\big(L_{p^2}^{|\vv|}+2(s-1)L_{p^2}^{|\vv|}\big)\le\frac{2s}{p}L_{p^2}^{|\vv|}$.

{\it The set $\cR_{p^2,s}$.} Here $M=p$, $N=p^2$, and the points are $\{\bsy_{a,k}/p\}$ with $\bsy_{a,k}=(a^{j-1}k)_{j\in\vv}$. Let $\bsh=(h_j)_{j\in\vv}\in C_{|\vv|}^\ast(p)$, put $h_j=0$ for $j\in[d]\setminus\vv$, and let $g(a)=\sum_{j=1}^{d}h_ja^{j-1}$. As in the case of $\cP_{p,s}$, some $h_j$ is not divisible by $p$. Then
\[\frac1{p^2}\sum_{a=0}^{p-1}\sum_{k=0}^{p-1}\exp(2\pi\icomp\,k\,g(a)/p)=\frac1p\,\#\{a: g(a)\equiv0\pmod p\}\le\frac{d-1}{p}\]
by Item~3 of Lemma~\ref{le_expsums}. Lemma~\ref{le_nied} gives the first inequality, and the second follows as for~$\cP_{p,s}$.
\end{proof}

\subsection{A transfer principle: from low-dimensional projections to the star discrepancy}\label{sub2}

\begin{lemma}\label{le_bonf}
For all integers $W\ge 0$ and $k\ge1$ we have
\[0\le(-1)^k\left({\mathbf 1}_{\{W=0\}}-\sum_{i=0}^{k-1}(-1)^i\binom{W}{i}\right)\le\binom{W}{k}.\]
\end{lemma}

\begin{proof}
For $W=0$ the middle expression is $(-1)^k(1-1)=0$. Let $W\ge1$. By induction on $j$, using Pascal's rule, we have $\sum_{i=0}^{j}(-1)^i\binom{W}{i}=(-1)^j\binom{W-1}{j}$ for all $j\ge0$. Hence the middle expression equals $(-1)^k(-1)^k\binom{W-1}{k-1}=\binom{W-1}{k-1}\ge0$. If $W<k$, this is $0$. If $W\ge k$, then $\binom{W}{k}=\frac{W}{k}\binom{W-1}{k-1}\ge\binom{W-1}{k-1}$.
\end{proof}

For $\bsalpha=(\alpha_1,\ldots,\alpha_s)\in(0,1]^s$ and $\uu\subseteq[s]$ put
\[F_\uu=F_\uu(\bsalpha):=\{\bsx\in[0,1)^s : x_j\ge\alpha_j \mbox{ for all } j\in\uu\},\]
with $F_\emptyset:=[0,1)^s$. For $\uu\ne\emptyset$ the set $F_\uu$ is a box whose sides in the coordinates $j\notin\uu$ are $[0,1)$. Hence
\begin{equation}\label{Fu}
|\Delta_{\cP}(F_\uu)|\le D_N(\cP_\uu),
\end{equation}
while $\Delta_{\cP}(F_\emptyset)=0$.

\begin{theorem}\label{thm_transfer}
Let $\cP$ be an $N$-point multiset in $[0,1)^s$, let $k\in\NN$, $A>0$ and $L\ge1$, and assume that
\begin{equation}\label{hyp}
D_N(\cP_\vv)\le A\,L^{|\vv|}\quad\mbox{for all } \vv\subseteq[s] \mbox{ with } 1\le|\vv|\le\min(k,s).
\end{equation}
\begin{enumerate}
\item If $k\ge s$, then $\disc(\cP)\le A\,L^{s}$.
\item If $k<s$, then for every $\varepsilon\in(0,1)$ with $k\ge c_0(1+\log\varepsilon^{-1})$ we have
\[\disc(\cP)\le (1+\mathrm{e}^{-1})\,\varepsilon+A\left(\frac{\mathrm{e}\,s\,L}{k}\right)^{k}.\]
\end{enumerate}
\end{theorem}

\begin{proof}
1.~This follows from \eqref{hyp} with $\vv=[s]$ and $\disc(\cP)\le D_N(\cP)$.

2.~Let $k<s$. Let $B=\prod_{j=1}^s[0,\alpha_j)$ with $\bsalpha\in[0,1]^s$. If $\alpha_j=0$ for some $j$, then $\Delta_{\cP}(B)=0$. So let $\bsalpha\in(0,1]^s$, and put $\beta_j:=1-\alpha_j\in[0,1)$ and
\[m:=1+\log\varepsilon^{-1},\qquad \Sigma:=A\left(\frac{\mathrm{e}\,s\,L}{k}\right)^{k}.\]

{\it Step 1: boxes with $\sum_{j=1}^s\beta_j\le m$.} For $\bsx\in[0,1)^s$ let $J(\bsx):=\{j\in[s]: x_j\ge\alpha_j\}$ and $W(\bsx):=|J(\bsx)|$. Then $\mathbf 1_B(\bsx)={\mathbf 1}_{\{W(\bsx)=0\}}$. Moreover, by the definition of $F_\uu$ we have $\mathbf 1_{F_\uu}(\bsx)=1$ if and only if $\uu\subseteq J(\bsx)$. Hence, for every $i\ge0$, the sum $\sum_{|\uu|=i}\mathbf 1_{F_\uu}(\bsx)$ counts the $i$-element subsets of $J(\bsx)$, that is,
\[\sum_{\substack{\uu\subseteq[s]\\ |\uu|=i}}\mathbf 1_{F_\uu}(\bsx)=\binom{W(\bsx)}{i}.\]
This includes the cases $i=0$ (where $F_\emptyset=[0,1)^s$ and both sides equal $1$) and $i>W(\bsx)$ (where both sides equal $0$). Put
\[T_k:=\sum_{i=0}^{k-1}(-1)^i\sum_{\substack{\uu\subseteq[s]\\ |\uu|=i}}\mathbf 1_{F_\uu},\qquad R_k:=\sum_{\substack{\uu\subseteq[s]\\ |\uu|=k}}\mathbf 1_{F_\uu}\ \ (\ge0),\qquad G:=\mathbf 1_B-T_k.\]
By Lemma~\ref{le_bonf}, applied pointwise with $W=W(\bsx)$, we have $0\le(-1)^kG\le R_k$ on $[0,1)^s$. Put
\[\xi:=\frac1N\sum_{n=0}^{N-1}(-1)^kG(\bsx_n)\qquad\mbox{and}\qquad \eta:=\int_{[0,1)^s}(-1)^kG(\bsx)\rd\bsx.\]
Then $0\le \xi\le\frac1N\sum_{n}R_k(\bsx_n)=\int R_k+\Delta_{\cP}(R_k)$ and $0\le \eta\le\int R_k$. Since $\xi$ and $\eta$ are both nonnegative,
\[|\Delta_{\cP}(G)|=|\xi-\eta|\le\max(\xi,\eta)\le\int_{[0,1)^s} R_k(\bsx)\rd\bsx+|\Delta_{\cP}(R_k)|.\]
Note that $\int R_k=e_k(\bsbeta):=\sum_{|\uu|=k}\prod_{j\in\uu}\beta_j$ is the $k$-th elementary symmetric polynomial of $\bsbeta=(\beta_1,\ldots,\beta_s)$. Since $\mathbf 1_B=T_k+G$, we obtain from linearity and \eqref{Fu}
\begin{align*}
|\Delta_{\cP}(B)|&\le|\Delta_{\cP}(T_k)|+|\Delta_{\cP}(R_k)|+e_k(\bsbeta)\le\sum_{i=1}^{k}\sum_{\substack{\uu\subseteq[s]\\ |\uu|=i}}D_N(\cP_\uu)+e_k(\bsbeta).
\end{align*}
Here the term $i=0$ does not appear, since $\Delta_{\cP}(F_\emptyset)=0$.

We estimate both terms. By \eqref{hyp} and $\binom{s}{i}\le s^i/i!$,
\[\sum_{i=1}^{k}\sum_{\substack{\uu\subseteq[s]\\ |\uu|=i}}D_N(\cP_\uu)\le A\sum_{i=0}^{k}\frac{(sL)^i}{i!}.\]
Since $sL\ge s>k$, we have $(sL)^i=(sL/k)^k\,k^i\,(k/(sL))^{k-i}\le(sL/k)^k\,k^i$ for $0\le i\le k$. Hence
\[A\sum_{i=0}^{k}\frac{(sL)^i}{i!}\le A\left(\frac{sL}{k}\right)^k\sum_{i=0}^k\frac{k^i}{i!}\le A\left(\frac{\mathrm{e}\,sL}{k}\right)^k=\Sigma.\]
Furthermore, $e_k(\bsbeta)\le(\beta_1+\cdots+\beta_s)^k/k!\le m^k/k!<(\mathrm{e}m/k)^k$. Since $k\ge c_0m$ and $c_0>\mathrm{e}$, this gives
\[e_k(\bsbeta)<\left(\frac{\mathrm{e}}{c_0}\right)^{k}\le\left(\frac{\mathrm{e}}{c_0}\right)^{c_0m}=\exp\big(-c_0(\log c_0-1)\,m\big)=\mathrm{e}^{-m}=\frac{\varepsilon}{\mathrm{e}}.\]
Hence $|\Delta_{\cP}(B)|\le\varepsilon/\mathrm{e}+\Sigma$ for every box with $\sum_j\beta_j\le m$.

{\it Step 2: boxes with $\sum_{j=1}^s\beta_j>m$.} Here $\lambda(B)=\prod_j(1-\beta_j)\le\exp(-\sum_j\beta_j)<\mathrm{e}^{-m}=\varepsilon/\mathrm{e}$, so $\Delta_{\cP}(B)\ge-\lambda(B)>-\varepsilon/\mathrm{e}$. For the upper bound, let $r$ be the smallest index with $\sum_{j=1}^r\beta_j\ge\log\varepsilon^{-1}$. Such an $r$ exists, since $\sum_{j=1}^s\beta_j>m>\log\varepsilon^{-1}$. By minimality of $r$ and $\beta_r<1$ we have $\sum_{j=1}^r\beta_j<1+\log\varepsilon^{-1}=m$. Let
\[B':=\prod_{j=1}^r[0,\alpha_j)\times[0,1)^{s-r}\supseteq B .\]
Then $\lambda(B')\le\exp(-\sum_{j\le r}\beta_j)\le\varepsilon$, and $B'$ is a box as in Step~1. Hence
\[\Delta_{\cP}(B)\le\frac{\#\{n:\bsx_n\in B\}}{N}\le\frac{\#\{n:\bsx_n\in B'\}}{N}=\lambda(B')+\Delta_{\cP}(B')\le\varepsilon+\frac{\varepsilon}{\mathrm{e}}+\Sigma.\]

Combining both steps gives $|\Delta_{\cP}(B)|\le(1+\mathrm{e}^{-1})\varepsilon+\Sigma$ for all anchored boxes $B$, which proves the theorem.
\end{proof}

\begin{rem}\rm
Theorem~\ref{thm_transfer} only uses the discrepancy of projections of order at most $k\approx c_0\log\varepsilon^{-1}$. It is a quantitative, discrepancy-theoretic form of the result of Even, Goldreich, Luby, Nisan and Veli\v{c}kovi\'c \cite{EGLNV} that $O(\log\varepsilon^{-1})$-wise independent distributions $\varepsilon$-fool combinatorial rectangles. Here the Weil bound provides ``approximate $k$-wise independence'' of the coordinates of the $p$-sets.
\end{rem}

\subsection{Proofs of the main results}\label{sub3}

\begin{proof}[Proof of Theorem~\ref{thm_main}]
By Proposition~\ref{pro_proj}, the hypothesis \eqref{hyp} holds for every $k\in\NN$ in each of the following cases:
\begin{itemize}
\item for $\cP_{p,s}$ with $A=s/\sqrt p$ and $L=L_p$;
\item for $\cQ_{p^2,s}$ with $A=2s/p$ and $L=L_{p^2}$;
\item for $\cR_{p^2,s}$ with $A=s/p$ and $L=L_p$.
\end{itemize}
In all cases $L\ge1$. Part~1 follows from Item~1 of Theorem~\ref{thm_transfer} with $k=s$.

For Part~2, let $k<s$ and put $\varepsilon:=\mathrm{e}^{1-k/c_0}$. If $\varepsilon\ge1$, then $(\mathrm{e}+1)\mathrm{e}^{-k/c_0}=(1+\mathrm{e}^{-1})\varepsilon>1$, and there is nothing to prove. Otherwise $\varepsilon\in(0,1)$ and $k=c_0(1+\log\varepsilon^{-1})$, so Item~2 of Theorem~\ref{thm_transfer} applies and gives the result, because $(1+\mathrm{e}^{-1})\varepsilon=(\mathrm{e}+1)\mathrm{e}^{-k/c_0}$.
\end{proof}

\begin{proof}[Proof of Corollary~\ref{cor_qpt}]
Let $a:=1+\log s$ and $b:=1+\log\varepsilon^{-1}$, so $a,b\ge1$. Put
\[\varepsilon':=\frac{\varepsilon}{2(1+\mathrm{e}^{-1})},\qquad k:=\left\lceil c_0\left(1+\log \frac{1}{\varepsilon'}\right)\right\rceil .\]
Since $\log(2(1+\mathrm{e}^{-1}))<1.0065$, we have
\begin{equation}\label{kbounds}
c_0\,b\le k\le c_0\,b+\delta,\qquad \delta:=4.615 .
\end{equation}
Moreover, since $\log(1/\varepsilon')>\log(2(1+\mathrm{e}^{-1}))>1$, we have $k>2c_0>7$, and hence $k\ge8$. Write $x:=\log p$, so that $L_p=\frac2\pi x+\frac75$. Let
\[x_0:=50\,ab .\]
We first prove Part~1, i.e., we show that every prime $p$ with $\log p\ge x_0$ satisfies $D_p^\ast(\cP_{p,s})\le\varepsilon$. By Bertrand's postulate there is such a prime with $p<2\lceil\mathrm{e}^{x_0}\rceil\le4\mathrm{e}^{x_0}$. Note that $x_0\ge50$, so $p\ge3$.

{\it Case A: $k<s$.} Then $s\ge9$, and in particular $a\ge1+\log5>2.609$. The present choice of $k$ implies $(\mathrm e+1)\mathrm e^{-k/c_0}\le(1+\mathrm e^{-1})\varepsilon'=\varepsilon/2$. Thus, by Item~2 of Theorem~\ref{thm_main} it suffices to show 
\begin{equation}\label{condA}
\phi(x):=x-2\log(2s/\varepsilon)-2k\log\left(\frac{\mathrm{e}\,s\,L_p}{k}\right)\ge0\qquad\mbox{for all } x\ge x_0 .
\end{equation}
For $x\ge x_0$ we have $L_p\ge\frac{2}{\pi}50\,ab>31\,b$. By \eqref{kbounds} we have $k\le 8.21\,b$, so $\phi'(x)=1-\frac{4k}{\pi L_p}>0$. Hence it suffices to verify $\phi(x_0)\ge0$.

The function $y\mapsto y\log(\mathrm{e}sL_p/y)$ is increasing for $y\le sL_p$, and $sL_p>31b>K:=c_0b+\delta$. Hence the last term in $\phi(x_0)$ can be bounded with $k$ replaced by $K$. At $x=x_0$ we have $L_p\le(\frac2\pi50\,a+\frac75)\,b\le(\frac{100}{\pi}+\frac75)\,ab$. Together with $K\ge c_0b$, $\log s=a-1$ and $\log a\le a/\mathrm{e}$, this gives
\[\log\left(\frac{\mathrm{e}\,s\,L_p}{K}\right)\le a+\log a+\tau\le(1+\mathrm{e}^{-1})\,a+\tau,\qquad \tau:=\log\Big(\frac{100/\pi+7/5}{c_0}\Big)<2.226 .\]
Moreover $2\log(2s/\varepsilon)=2(\log2+a-1+b-1)\le2a+2b$. Therefore
\[x_0-\phi(x_0)\le2a+2b+2c_0(1+\mathrm{e}^{-1})\,ab+2c_0\tau\,b+2\delta(1+\mathrm{e}^{-1})\,a+2\delta\tau .\]
Using $a\le ab$, and $b\le ab/2.609$ and $1\le ab/2.609$, the right-hand side is at most
\[ab\left(2+\frac{2}{2.609}+9.825+\frac{15.99}{2.609}+12.63+\frac{20.55}{2.609}\right)<39.3\,ab<x_0 .\]
Hence $\phi(x_0)>0$.

{\it Case B: $k\ge s$.} Here Item~1 of Theorem~\ref{thm_main} applies, and its bound contains no additional error term. So it suffices that $\frac{s}{\sqrt p}L_p^s\le\varepsilon$, i.e., after taking logarithms,
\[\psi(x):=x-2\log(s/\varepsilon)-2s\log L_p\ge0\qquad\mbox{for all } x\ge x_0 .\]
By \eqref{kbounds} we have $s\le k\le 8.21\,b$. For $x\ge x_0$ we have $L_p>31b>3.7s$, hence $\psi'(x)=1-\frac{4s}{\pi L_p}>0$, and it suffices to verify $\psi(x_0)\ge0$. At $x=x_0$, since $x_0\ge 4$, we have $L_p\le x_0$, and hence $\log L_p\le\log x_0=\log50+\log a+\log b$. We bound the three resulting terms.

First, the function $y\mapsto y/(1+\log y)$ is increasing on $[1,\infty)$. With $s\le8.21b$ this gives
\[\frac{s}{a}\le\frac{8.21\,b}{1+\log(8.21\,b)}\le\frac{8.21\,b}{3.105+\log b}\le2.645\,b .\]
Hence $2s\log50\le2\cdot2.645\cdot3.913\,ab<20.71\,ab$ and
\[2s\log b\le 2\cdot8.21\,ab\,\frac{\log b}{3.105+\log b}\le16.42\,ab .\]
Second, $b\ge s/8.21$ and $\log a\le a/\mathrm{e}$ give $2s\log a\le2\cdot8.21\,b\,\frac{a}{\mathrm{e}}<6.05\,ab$. Third, $2\log(s/\varepsilon)=2(a-1)+2(b-1)\le2a+2b\le4ab$. Altogether,
\[x_0-\psi(x_0)<(4+6.05+16.42+20.71)\,ab<47.2\,ab<x_0 .\]

Hence, for every prime $p$ with $\log p\ge x_0$, we have $D_p^\ast(\cP_{p,s})\le\varepsilon/2+\varepsilon/2=\varepsilon$ in Case~A, and $D_p^\ast(\cP_{p,s})\le\frac{s}{\sqrt p}L_p^s\le\varepsilon$ in Case~B. This proves Part~1.

{\it Part~2.} Let $p$ be a prime with $\log(p^2)\ge x_0$, put $N:=p^2$ and $y:=\log N$, and let $L:=\frac2\pi y+\frac75=L_{N}$. Since $L_p\le L_{p^2}=L$ and the right-hand sides in Theorem~\ref{thm_main} are increasing in $L_p$ and $L_{p^2}$, Theorem~\ref{thm_main} gives
\begin{align*}
D_{N}^\ast(\cR_{N,s})&\le\frac{s}{\sqrt N}L^{s},\qquad D_{N}^\ast(\cQ_{N,s})\le\frac{2s}{\sqrt N}L^{s},\qquad\mbox{and, for } k<s,\\
D_{N}^\ast(\cR_{N,s})&\le(\mathrm{e}+1)\mathrm{e}^{-k/c_0}+\frac{s}{\sqrt N}\left(\frac{\mathrm{e}sL}{k}\right)^{k},\\
D_{N}^\ast(\cQ_{N,s})&\le(\mathrm{e}+1)\mathrm{e}^{-k/c_0}+\frac{2s}{\sqrt N}\left(\frac{\mathrm{e}sL}{k}\right)^{k}.
\end{align*}
The bounds for $\cR_{N,s}$ are at most those for $\cQ_{N,s}$, so it suffices to consider $\cQ_{N,s}$. These bounds are exactly the bounds for $\cP_{p,s}$ used in the proof of Part~1, with $\log p$ replaced by $y=\log N$ and $s/\sqrt p$ replaced by $2s/\sqrt N$. With the same $k$ as in Part~1, the conditions \eqref{condA} and $\psi\ge0$ therefore become
\begin{align*}
y-2\log(4s/\varepsilon)-2k\log\left(\frac{\mathrm{e}sL}{k}\right)&\ge0\qquad\mbox{(Case A)},\\
y-2\log(2s/\varepsilon)-2s\log L&\ge0\qquad\mbox{(Case B)}.
\end{align*}
The proof of Part~1 applies verbatim, except for the terms $2\log(2s/\varepsilon)$ and $2\log(s/\varepsilon)$, which are now replaced by $2\log(4s/\varepsilon)$ and $2\log(2s/\varepsilon)$. These still satisfy the estimate used there, because
\begin{align*}
2\log(4s/\varepsilon)&=2a+2b+2(\log4-2)\le2a+2b,\\
2\log(2s/\varepsilon)&=2a+2b+2(\log2-2)\le2a+2b .
\end{align*}
Hence both conditions hold for all $y\ge x_0$, and $D_{N}^\ast(\cQ_{N,s})\le\varepsilon$ and $D_{N}^\ast(\cR_{N,s})\le\varepsilon$. Finally, by Bertrand's postulate there is a prime $p$ with $\ell\le p<2\ell$, where $\ell:=\lceil\mathrm{e}^{x_0/2}\rceil$. Then $\log(p^2)\ge x_0$ and $N=p^2<4\ell^2\le4(\mathrm{e}^{x_0/2}+1)^2\le16\mathrm{e}^{x_0}$.
\end{proof}

\begin{proof}[Proof of Corollary~\ref{cor_rate}]
Let $k:=\lfloor \log p/(4\log(\mathrm{e}sL_p))\rfloor$, and note that $\mathrm{e}sL_p>1$.

If $k=0$, then $\log p/(4\log(\mathrm{e}sL_p))<1$, and the first term on the right-hand side is larger than $5\mathrm{e}^{-1/c_0}>1$, so the bound is trivial.

If $k\ge1$, then $(\mathrm{e}sL_p)^k\le p^{1/4}$. If $k\ge s$, Item~1 of Theorem~\ref{thm_main} gives $D_p^\ast(\cP_{p,s})\le\frac{s}{\sqrt p}L_p^s\le\frac{s}{\sqrt p}(\mathrm{e}sL_p)^k\le s\,p^{-1/4}$. If $1\le k<s$, Item~2 of Theorem~\ref{thm_main} gives the second term $\frac{s}{\sqrt p}(\mathrm{e}sL_p/k)^k\le s\,p^{-1/4}$. For the first term, $k\ge\log p/(4\log(\mathrm{e}sL_p))-1$ implies
\[(\mathrm{e}+1)\,\mathrm{e}^{-k/c_0}\le(\mathrm{e}+1)\,\mathrm{e}^{1/c_0}\exp\left(-\frac{\log p}{4c_0\log(\mathrm{e}sL_p)}\right),\]
and $(\mathrm{e}+1)\mathrm{e}^{1/c_0}<5$. This proves the bound for $\cP_{p,s}$.

For $\cQ_{N,s}$ and $\cR_{N,s}$ with $N=p^2$, we argue in the same way with
\[k:=\left\lfloor\frac{\log N}{4\log(\mathrm{e}sL_N)}\right\rfloor,\]
so that $(\mathrm{e}sL_N)^k\le N^{1/4}$ if $k\ge1$. By Theorem~\ref{thm_main} and $L_p\le L_{p^2}=L_N$, the bounds for $\cQ_{N,s}$ and $\cR_{N,s}$ are those for $\cP_{p,s}$ with $p$ replaced by $N$, $L_p$ replaced by $L_N$, and $s/\sqrt p$ replaced by $2s/\sqrt N$ and $s/\sqrt N$, respectively. The argument above then gives the second term $2s\,N^{-1/4}$ for $\cQ_{N,s}$ and $s\,N^{-1/4}$ for $\cR_{N,s}$, while the first term is unchanged with $\log p$ and $L_p$ replaced by $\log N$ and $L_N$.
\end{proof}

\subsection{Proof of the result for the weighted case}\label{sub4} 

\begin{proof}[Proof of Corollary~\ref{cor_weighted}]
Let $\emptyset\ne\uu\subseteq[s]$ and $\bsalpha\in[0,1]^s$, and put $B_\uu:=\prod_{j \in \uu}[0,\alpha_j)$. If $\gamma_\uu\le\varepsilon$, then $\gamma_{\uu} |\Delta_{\cP_\uu}(B_\uu)|\le\varepsilon$. If $\gamma_\uu>\varepsilon$, then $\gamma_j\ge\gamma_\uu>\varepsilon$ for every $j\in\uu$ (since all $\gamma_j\le1$), so $\uu\subseteq[\min(s,s_\varepsilon)]$ by monotonicity. Hence, since $\gamma_\uu\le1$,
\[\gamma_{\uu} \left|\Delta_{\cP_\uu}(B_\uu)\right| \le D_p^\ast\big((\cP_{p,s})_{[\min(s,s_\varepsilon)]}\big)=D_p^\ast(\cP_{p,\min(s,s_\varepsilon)}).\]
For the second statement, if $s_\varepsilon=0$, then the first statement gives $D_{p,\bsgamma}^\ast(\cP_{p,s})\le\varepsilon$ for every prime $p$, so any prime $p\le4\mathrm{e}^{50(1+\log\varepsilon^{-1})}$ works. If $s_\varepsilon\ge1$, the second statement follows from Corollary~\ref{cor_qpt} applied in dimension $s_\varepsilon$: the prime found there for $(\varepsilon,s_\varepsilon)$ also works in every dimension $s'\le s_\varepsilon$, because $D_p^\ast(\cP_{p,s'})\le D_p^\ast(\cP_{p,s_\varepsilon})$ for $s'\le s_\varepsilon$.
\end{proof}

\section*{Acknowledgements} 

The work of J. D. was supported in part by a grant of access to OpenAI models through the ChatGPT for Academic Researchers program. The work of F. P. was funded in part by the Austrian Science Fund (FWF) 10.55776/PAT1173425.

\section*{Declaration of generative AI use}
The authors used Claude Opus 5.5 and ChatGPT-6.1 Terra in the preparation of the article. The authors independently verified the AI-generated mathematical arguments, calculations, references, and conclusions, and subjected the AI draft to a thorough revision.

\vspace{0.5cm}
\noindent{\bf Authors' addresses:}

\noindent Josef Dick, School of Mathematics and Statistics, The University of New South Wales, Sydney, NSW 2052, Australia. 

\noindent Email: josef.dick@unsw.edu.au \\

\noindent Friedrich Pillichshammer, Institut f\"{u}r Finanzmathematik und Angewandte Zahlentheorie, Universit\"{a}t Linz, Altenbergerstra{\ss}e 69, A-4040 Linz, Austria. 

\noindent Email: friedrich.pillichshammer@jku.at

\end{document}